\documentclass[11pt,oneside]{article}
\usepackage{authblk}
\usepackage{amsthm, amsmath, amssymb, bbm, mathtools}
\usepackage{graphicx, wrapfig, caption, subcaption}
\graphicspath{ {./img/} }
\allowdisplaybreaks

\def\E{\mathbb{E}}
\def\R{\mathbb{R}}
\def\N{\mathbb{N}}

\def\P{\mathbb{P}}
\newcommand*\dd{\mathop{}\!\mathrm{d}}
\allowdisplaybreaks

\newtheorem{theorem}{Theorem}[section]
\newtheorem*{assumption*}{Assumption}
\newtheorem{remark}{Remark}[section]
\newtheorem{lemma}{Lemma}[section]

\title{Optimality in stochastic matching I: average cost with bounded regret in heavy traffic}
\author[1]{Doan Dai Nguyen}
\author[1]{Ana Bu\v{s}i\'{c}} 
\author[2]{Sean Meyn}
\affil[1]{Inria and DI ENS, École Normale Supérieure\\PSL University, Paris, France}
\affil[2]{University of Florida, Department of Electrical and Computer Engineering }

\begin{document}
	\maketitle
	\begin{abstract}
		Stochastic matching on graphs arises naturally in many real-life applications, in some of which it is critical to minimise the waiting time. More generally, under Little's law, it can be seen as minimising average holding cost for some linear cost functions. Whilst in stochastic matching on bipartite graphs, an asymptotically optimal policy was given \cite{Busic2015}, the same problem remains open for the general graphs.
		
		In this work, using workload relaxation and in some appropriate heavy-traffic regime, we construct an asymptotically optimal matching policy with bounded regret, even though the minimum average costs grows unbounded.
	\end{abstract}
	
	\section{Introduction}

This article is the first in a series on optimality in stochastic matching problem on a hypergraph $G$, whose vertices denote the classes of arriving items, and whose hyperedges denote the matching types, which are the possible groupings of items whereby the matched items leave the queue. More precisely, a collection of items may form a type-$e$ matching if their corresponding classes form a hyperedge $e$. Over time, it may occur that at a given moment, multiple matchings are possible, and by specifying a matching policy, one decides which matchings (possible none) to make.

\subsection{Motivation}

A real-life application is home swap platforms, where the users may agree to live in each other's house for a set time. On the one hand, as benefited from the introduction of peer-to-peer model in this domain via Airbnb, it has proven to be a popular alternative to traditional hotels \cite{VonBriel2021}. On the other hand, there is typically a small fee for the users, which can be annually or per swap, for the platform maintenance; some platforms which were used to be non-profit or free saw themselves being forced to realign their business model, after the Covid-19 pandemic had made a significant reduction in their alternative revenue sources, such as advertisements or donations \cite{VonBriel2021}.

In this example, the vertices are classes of users, for instance based on location or house characteristics, and the edges are the possible exchanges; as the swap involves only two parties, the hyperedges are simply edges. Home swap requests arrive randomly, and a matching policy is used to propose the swaps; for simplicity, we assume that all proposals are accepted.

The first requirement in designing a good matching policy is ensuring finite waiting time; the question of finding stability criteria, that is knowing when such a policy exist, was addressed by Mairesse and Moyal \cite{Mairesse2016} and later by Comte et al. \cite{Comte2021}.

Once stability is possible, the next question is to find an optimal policy amongst all stabilising policy. There are two ways to interpret the word ``optimal''.
\begin{itemize}
	\item From the platform's viewpoint, optimality is understood in the profit sense. For each matching, there is an associated reward, and one naturally aims at maximising the long-term revenue.
	
	\item From the user's viewpoint, one way to see optimality is in the waiting-time sense. Naturally, it would be desirable to minimise the waiting time before being matched, as any delays would incur costs to the platform, such as customer lost.
\end{itemize}

On the one hand, it is not clear whether these two viewpoints are compatible; it is not the case in the classical queueing theory \cite{StidhamJr.1978} or in Markov Decision Processes \cite{Ross1989}. On the other hand, stochastic matching has been shown to capture many other real-life applications. In some of these systems, this latter criterion proves to be vital, such as in kidney paired exchange. Prolonged pre-transplant dialysis was shown to be correlated to the patient death \cite{Helantera2014}, so it is of great importance to minimise waiting time.

The second point of view can be taken to be cost minimisation; the motivation behind this name is that if we assume no customers abandon the queue before being matched, then per Little's law, the average waiting time is directly related to the average queue length, which can be seen as the cost to maintain the queue. Finding such cost-minimising policies constitutes the subject of this article.

\subsection{Literature review}

\subsubsection{Reward maximisation}

On the one hand, regarding reward maximisation, it has been studied in case of double-ended queues, for example, an article by Liu and Weerasinghe \cite{Liu2022} and references therein), where the model's size allows exact calculations. In this case, items may abandon the queue before being matched; this is necessary as to ensure the model's stability \cite[Theorem 2]{Mairesse2016}.

In the more general case, this was first addressed by Nazari and Stolyar \cite{Nazari2019}, though the optimality criterion is not the usual average-cost criterion in stochastic game theory. The latter was addressed by Gupta \cite{Gupta2024} and Kerimov et al. \cite{Kerimov2024, Kerimov2025, Kerimov2026}, under (various not-necessarily-equivalent versions of) a criterion called General Position Condition, wherewith they characterised the lower bound using an associated parameter called General Position Gap. This bound was then asymptotically obtained with bounded hindsight regret whilst assuming to know the arrival rates; this last restriction was later removed via a primal-dual policy by Wei et al. \cite{Wei2023}. However, General Position Condition does not follow from the stability \cite[Section 6.4.1]{Comte2021}.

\subsubsection{Variations}

It should be noted that the literature in this topic is vast and diverse, with numerous variants of the classical stochastic matching model as introduced by Bu\v{s}i\'{c} et al. \cite{Busic2013} and by Mairesse and Moyal \cite{Mairesse2016}. In this subsection, we mention a few example.

There is also a related but separated line of literature where the reward of each matching may be adjusted via a pricing policy, which in turns affects the arrival rates. In case of stochastic bipartite matching models, when the arrival rates are proportionally scaled, Varma et al. devised asymptotic lower bound for the long-run average reward, and constructed optimal policies up to a multiplicative constant \cite{MahavirVarma2020}. This was done knowing the arrival rates as a function of the set cost; Yang and Ying later removed this constrained by a learning-base policy, at the expense of a worse regret \cite{Yang2025}. Finally, Yang et al. recently combined the best of both papers \cite{Yang2026}.

A special case of stochastic matching is the bipartite model \cite{Busic2013}, meaning $G$ is a bipartite graph with a \textit{supply} side and a \textit{demand} side.

Hu and Zhou considered reward maximisation in a variant of this model, motivated by applications in ride-hailing \cite{Hu2022}. The model's stability is generally not guaranteed, and is well-characterised \cite{Busic2013} but would have complicated the analysis, so instead they assumed that all matchings are in theory possible, but the unfeasible ones bring zero profit. \"{O}zkan and Ward considered another variant of the bipartite model where the geographical constraints between drivers and customers are modelled, and the matchings are probabilistic \cite{Ozkan2020}.

In both these works, the networks are open, in that external items come and leave the system; Banerjee et al. considered the closed systems, in that the number of items in the system is constant \cite{Banerjee2018}. \"{O}zkan and Ward considered reneging only on supply side; AmaniHamedani considered a model similar to that of Hu and Zhou, but with reneging on both sides \cite{Amanihamedani2025}.

\subsubsection{Holding cost minimisation}

On the other hand, regarding cost minimisation, much less is known. Due to applications in organ transplant, it has also been studied in case of double-ended queues with reneging \cite{Zenios1999}. Cadas et al. characterised optimal policies for quasi-complete bipartite matching models \cite{Cadas2022}.

In the general case, Gurvich and Ward addressed cost minimisation in finite horizon, where they allow the arrival rates to vary over time. Similar to the model in the works of Gupta \cite{Gupta2024} and Kerimov \cite{Kerimov2024}, Gurvich and Ward allowed $G$ to be a hypergraph, whilst no stability criteria was known at the time \cite{Rahme2021}. As such, to ensure the model's stability, the analysis was done under a technical condition \cite[Assumption 1]{Gurvich2014}, which is now known to be stronger than the model's stability \cite{Nguyen2026}.

Most relevant to this article is that by Bu\v{s}i\'{c} and Meyn, where instead of using linear programming relaxation as was done in other works in this Subsection, they used workload relaxation to devise an asymptotically optimal policy with bounded regret with respect to average cost criterion \cite{Busic2015}. The analysis used only a characterisation of the model's stability \cite{Busic2013}, at the expense of being done with bipartite matching model.

\subsubsection{Workload relaxation}

Meyn introduced this technique in context of queueing networks \cite{Meyn2003} and showed how to achieve asymptotic optimality. The construction was explicit but depended upon the heavy-traffic scaling; the dependence was later removed, first for some particular networks \cite{Meyn2005}, and finally for general networks \cite{Meyn2009}, where the analysis was also simplified. The regret was logarithmic, which had been suggested by diffusion limit, but until then was only verified for some special cases, such as single queue and generalised Jackson networks \cite[Section 1]{Meyn2009}.

However, in the context of stochastic matching, to our knowledge, the work by Bu\v{s}i\'{c} and Meyn for bipartite models \cite{Busic2015} has been the only application of this framework.

\subsection{Contributions and organisation}

The goal of this article is to address the problem of holding cost minimisation for general matching models. The analysis assumed only a characterisation of the model's stability \cite{Mairesse2016}, and used workload relaxation as was done for bipartite models; the differences between two models means that the definition of workload and the subsequent analysis must be adapted, which is not a trivial task.

We consider hereinafter the unweighted matching models on graphs with individual arrivals.

As we will see, the analysis relies critically on some ideas, but they are not directly generalisable, and in fact, finding a correct generalisation is by itself a difficult task. As such, we deliberately postpone generalisations to multiplicities, batch arrivals, and matching on hypergraphs to subsequent articles in this series, in favour of a clearer exposition for the graph case.

This article is organised as follow:
\begin{itemize}
	\item In Section \ref{section: lower bound}, we construct a lower bound using workload relaxation, as well as introducing the idleness process $I$ and a requirement on $I$ in constructing an approximately optimal policy.
	
	\item In Section \ref{section: upper bound}, we complement the previous Section by constructing an approximately optimal policy, which, in addition to ensuring the requirement on $I$, must also decrease the holding cost in most cases.
	
	This requires controlling and bounding the rates at which the matchings are realised. In the bipartite case \cite{Busic2015}, this was done by interpreting the matching rates as a solution of a flow problem, then perturbing the solution appropriately.
	
	In this article, this is accomplished using only the arrival rates, whence the policy construction and the assumptions' necessity are made clear.
	
	\item Finally, the construction of our policy essentially reduces to finding a bottleneck (cf. Section \ref{section: preliminaries}), which we address in Section \ref{section: bottleneck} by showing that this problem, and thus the construction of our policy, can be done in polynomial time.
	
	The analogue of this problem for the bipartite case was solved \cite{Busic2013} by seeing it as a flow problem, which arises naturally. In contrast, to our knowledge, there seems to be no natural ways for this argument to carry over. Instead, we address it by interpreting the bottleneck as a solution of integer programming problem, then showing that its linear programming relaxation is totally dual integral.
\end{itemize}

Aside from the aforementioned, Section \ref{section: preliminaries} introduces notations and our setting, and Section \ref{section: conclusion} concludes with some final remarks.
	\section{Preliminaries}
\label{section: preliminaries}

\subsection{Matching models}

We review the definition of matching models as introduced by Mairesse and Moyal \cite{Mairesse2016}.

First, we have a matching graph $G = (V, E)$, which is a simple, connected, undirected graph whose vertices $v$ denote the item classes, and whose edges $e$ denote matching types. We may see each edge $e$ as a subset of two elements in $V$, so by abuse of notation, we write $v \in e$ to say that $e$ contains $v$ as one of its endpoints. Similarly, we may also see $G$ as a subset of $V \times E$, and say that $(v, e) \in G$ if and only if $e \in E$ and $v \in e$.

We equip it with a buffer $Z = (Z_v(t))_{v \in V, t \in \N}$ and a measure $\mu$ of support $V$, meaning $\mu_v > 0$ for all $v \in V$.

A realisation of the model is as follow: first we start with some initial buffer $Z(0)$. Then, at time $t$, a vertex $v$ is drawn i.i.d. according to $\mu$, and a class-$v$ item arrive in the buffer, waiting to be matched.

If for some edge $e = \{u, v\}$, we have a class-$u$ and a class-$v$ item, we may match them to form a type-$e$ matching; this is, however, \emph{not} an obligation. But if we choose to realise such match, the chosen items will leave the buffer.

\subsection{Matching policies}

It may occur at some point that multiple matchings are possible, but not all at the same time. As such, decisions must be made regarding which matchings to realise, if any, and one does that by specifying a matching policy $\Phi$.

To formally describe the dynamics of a matching model under $\Phi$, let $A(t) = (A_v(t))_{v \in V}$ be the arrival process, that is, $A_v(t)$ is the number of class-$v$ items arriving at time $t$.

The buffer state before any matching realises at time $t$ is given by $B(t) = Z(t-1) + A(t)$. Matchings realised at time $t$ can be expressed as a tuple $m(t) = (m_e(t))_{e \in E} \in \N^E$ where $m_e(t)$ is the number of type-$e$ matching realised at time $t$. The number of matched class-$v$ items at time $t$ is thus given by $ M_v(t) = \sum_{e \ni v} m_e(t)$. These matchings must be feasible, meaning that for all $v\in V$, we have $M_v(t) \leq B_v(t)$. However, we can always choose not to realise any matchings, meaning $M(t) = 0$.

Finally, the resulting buffer state is given by
\[
	Z(t) = B(t) - G \cdot m(t) = Z(t-1) + A(t) - M(t),
\]
where $G$ is now seen as its incidence matrix in $\{0, 1\}^{V \times E}$. In this way, $\Phi$ can be seen as a collection of random functions $(\Phi_t)_{t \in \N}$ where $\Phi_t$ taking $B(t)$ and returning $m(t)$; we consider random functions as to allow randomised policies without loss of generality.

Naturally, we require that $\Phi$ be non-anticipative, meaning $\Phi_t$'s values may depend only on the information available at time $t$, which are the arrivals up to time $t$, the decisions made before time $t$, and possibly some independent source of randomness, should $\Phi$ be a randomised policy.

Formally speaking, let $U = (U(t))_{t \in \R_{\geq 0}}$ be a sequence of independent random variables, and $\mathcal{H}_t = \sigma(\{A(t'), U(t') \mid t' \leq t\})$ be the Borel $\sigma$-algebra generated by the arrivals $(A(t'))_{t' \leq t}$ and the randomness source $(U(t'))_{t' \leq t}$, then $\mathcal{H}$ is a filtration, to which we require that $\Phi$ be adapted.

If $\Phi_t$ depends only on $A(t)$, $Z(t)$, $U(t)$, and $t$, we say that $\Phi$ is Markovian, and if furthemore, $\Phi_t$ is Markovian but does not depend on $t$, then it has no notion of time, and we say that $\Phi$ is stationary.

\begin{remark}
	One may recognise that we have ignored the \emph{exact time of arrival}. In the language of Bu\v{s}i\'{c} et al. \cite{Busic2013}, this means that we are only considering commutative policies.
	
	Indeed, our setting is only a \emph{representation} of the matching model, and not a \emph{characterisation}, in the sense that multiple matching models may induce the same process $Z$. However, as we will see below, the notion of stability and  optimality are defined only on $Z$, this incurs no definitional loss; as we will see, there exists an asymptotic optimal policy using $Z$ and not the order of arrivals, this incurs no result loss either.	
\end{remark}

\subsection{Cost and optimality}

As it is common in literature \cite{Cadas2022, Busic2015, Meyn2005}, we consider a linear cost function represented by a positive vector $c \in \R_{> 0}^V$, where for a buffer state $Z(t)$ at time $t$, its holding cost is simply its weighted $L_1$-norm,
\[
	\|Z(t)\|_{1, c} = \sum_{v \in V} c_v |Z_v(t)|,
\]
which we suppress the subscript and simply write hereinafter $\|Z(t)\|_c$. All norms are understood to be (weighted) $L_1$-norm unless stated otherwise.

The long-run average cost is given by
\[
	\eta = \limsup_{T \to \infty} \frac{1}{T} \sum_{t = 0}^{T-1} \E[\|Z(t)\|_c].
\]

A special case is when $c_v = 1$ for all $v \in V$, implying $\|Z(t)\|_c = \|Z(t)\|_1$ is the queue length at time $t$, and $\eta$ is the long-term average queue length.

Now we may state formally our problem: given a matching model $(G, \mu)$, finding policies aiming at realising the minimum average cost $\eta^* = \min_{\Phi} \eta$.

\subsection{Stability and heavy-traffic regime}

Of course, $\eta$ can be infinite; if the model behaves badly enough, $\eta$ is infinite for all policies, meaning $\eta^*$ is also infinite and the problem is ill-defined. To remedy this, we first require that $(G, \mu)$ be stabilisable.

Similar to our previous works \cite{Nguyen2026}, we say that $(G, \mu)$ is stabilisable if there exists a policy such that at any given point, the expected time to clear the buffer is finite, meaning that for all $T \geq 0$, we have
\[
	\E[\min\{t \mid Z(T + t) = 0\} \mid \mathcal{H}_T] < \infty.
\]
For the graph case, we have shown that this is equivalent to the usual \texttt{NCOND} characterisation by Mairesse and Moyal \cite[Section 6]{Nguyen2026}. Under these equivalent condition, there are stationary stabilising polices \cite{Mairesse2016}.

Recall the condition \texttt{NCOND}, which states that for all independent sets $U$, we have $\mu(U) < \mu(N(U))$ where $N(U) = \{v \mid \exists u \in U, \{u, v\} \in E\}$ is the neighbourhood of $U$. One may compare this with the analogous \texttt{NCOND} for bipartite model \cite{Busic2013} which states that for a bipartite matching model $(G, \mu)$ where $G = (A \cup B, E)$ is a bipartite graph and $\mu$ is a probability distribution on $E$, for all subsets $U$ of $A$ or $B$ (but not both), we have $\mu(U) < \mu(N(U))$.

In a sense, the number $\delta = \min_U \mu(N(U)) - \mu(U)$ measures how close we are to stability; if $\delta \leq 0$, then it is unstable. Our heavy traffic regime is characterised by the fact that $\delta$ tends to $0$: that is, we consider a sequence of probability distribution $(\mu_n)_{n \geq 2}$ such that
\[
	\delta_n = \min_U \mu_n(N(U)) - \mu_n(U) \xrightarrow{n \to \infty} 0.
\]
We will hereinafter suppress the subscript $n$ whenever the context is clear. We require that $n \geq 2$, as we will use $\delta_0$ and $\delta_1$ for other quantities.

The independent sets $U$ realising $\delta$, plays a critical role, in the sense that they characterises the buffer states which are the hardest to stabilise. These sets are called the bottlenecks. In case of bipartite graph, Bu\v{s}i\'{c} and Meyn assumed that there is only one bottleneck, meaning that such an independent set $U$ is unique and uniform for all $n$ large enough. This is in line with other works in heavy traffic theory of stochastic networks \cite{Meyn2009}, and in this article, we have the same assumption.

For convenience, we denote $N = N(U^*)$ and $R = V \setminus (U^* \cup N)$, so that we have a partition $V = U^* \sqcup N \sqcup R$.

In addition to the uniqueness of the bottleneck, we also assume that it occurs a non-negligible portion of time, so that its behaviour truly captures the model's dynamics. In fact, we assume that $\mu(\{v\})$ is uniformly bounded from below for all $v \in N$, which is mildly stronger, but still weaker than the assumptions used in the analysis of the bipartite case \cite[Assumption (A2)]{Busic2015}.

Finally, we also have an assumption on the neighbour of $N$, which mirrors the same assumption for the bipartite case \cite[Assumption (A3)]{Busic2015}. In both case, these assumptions are used to match the excess reserve of items (cf. Section 4.4).

\begin{assumption*}
	\hfill
	\begin{enumerate}
		\item There exist an independent set $U^*$ and an absolute constant $\delta_0 > 0$ such that 
		\begin{itemize}
			\item $\delta_n = \mu_n(N(U^*)) - \mu(U^*) \xrightarrow{n \to \infty} 0$, and
			\item for all $n$ large enough and for all non-empty independent sets $U \neq U^*$, we have $\mu_n(N(U)) - \mu_n(U) \geq \delta_0$.
		\end{itemize}
		\item There exists $\mu_0 > 0$ such that $\mu_n(\{v\}) \geq \mu_0$ for all $v \in N$ and $n$ sufficiently large.
		\item For every $u \in N$, there exists an edge between $u$ and some $v \in U \setminus U^*$.
	\end{enumerate}
\end{assumption*}

Note that a priori, the model's stability does not guarantee $\eta^*$ to be finite. However, in our case, $\eta^*$ is finite, and we may approach it with a constructive policy. This constitutes the main theorem of this article. 

\begin{theorem}
	\label{theorem: main theorem}
	Under this regime, there exists a stationary policy such that its average cost $\eta$ satisfies
	\[
		\eta^* \leq \eta \leq \eta^* + O(1),
	\]
	where the regret term $O(1)$ does not depend on $\delta$.
\end{theorem}
	\section{Lower bound}
\label{section: lower bound}

\subsection{Workload process}

To motivate the workload relaxation, we first elaborate further on the stability criterion as discussed in the previous Section.

Consider a given buffer state $Z(t) = z$, and assume that all possible matchings are made, so that for every edge $e = \{u, v\}$, either $z_u = 0$ or $z_v = 0$. By this assumption, the support $U$ of $z$, given by $U = \{u \mid z_u > 0\}$, is an independent set. On average, during this epoch, there are $\mu(U)$ items arriving in $U$, and $\mu(N(U))$ items arriving in $N(U)$. Each of the latter will be matched immediately, so the total number of items of classes in $U \cup N(U)$ increases in expectation by $\mu(U) - \mu(N(U))$.

What the stability criterion tells us is that $\mu(U) - \mu(N(U)) < 0$, so regardless of the current buffer state, we can always expect to match some of the \emph{current} items; if an item of some other class arrives, we repeat the same argument with another independent set. In rough terms, it suggests that assuming no items of classes outside $U \cup N(U)$ arrive, we may expect the buffer to be cleared after $\frac{\|z\|_1}{\mu(N(U)) - \mu(U)}$ epochs. In this sense, the bottleneck $U^*$ corresponds to the buffer states that are the ``hardest'' to clear.

Of course, this reasoning is done whilst excluding other classes, but a way to formalise this intuition is by considering $W(t) = \sum_{u \in U} Z_u(t) - \sum_{v \in N(U)} Z_v(t)$. This underpins the workload relaxation approach.
	
More specifically, let $\omega^* = (\omega_v^*)_{v \in V} \in \{-1, 0, 1\}^V$ be a vector defined by
\[
	\omega_v^* =
	\begin{cases}
		1 & \text{ if } v \in U^* \\
		-1 & \text{ if } v \in N(U^*) \\
		0 & \text{ otherwise}
	\end{cases},
\]
then we project the process $Z$ onto $\omega^*$, and define the workload process $W_0(t) = \langle \omega^*, Z(t) \rangle$.

Using the process $A$ and $M$, we define $I_0(t) = -\langle \omega^*, M(t)\rangle$ and $\Delta_0(t) = \delta + \langle \omega^*, A(t) \rangle$, which gives
\[
	W_0(t+1) = W_0(t) - \delta + I_0(t+1) + \Delta_0(t+1).
\]
One may now recognise the workload process in the form as defined by Meyn \cite[Eq (7.30)]{Meyn2007}.

Moreover, we can define the effective cost function $|\cdot|_c : \R \to \R_{\geq 0}$ so that $|W_0(t)|_c \leq \|Z(t)\|_c$. The motivation is that by taking the long term average
\[
	\eta_0 = \limsup_{T \to \infty} \frac{1}{T} \sum_{t = 0}^{T-1} |W_0(t)|_c,
\]
we have a lower bound $\eta_0 \leq \eta$. Minimising over all policies, we have $\eta^*_0 \leq \eta^*$ where $\eta^*_0 = \min_\Phi \eta_0$.

To get the best lower bound possible, naturally for a given workload $w = \langle \omega^*, z\rangle$, we want
\[
	|w|_c = \min_{\langle \omega^*, z \rangle = w} \|z\|_c.
\]
This is a linear programming problem, whose solution can be expressed explicitly.

\begin{lemma}
	We have
	\[
		|w|_c = \begin{cases}
			c_+ w& \text{ if } w \geq 0 \\
			-c_- w& \text{ otherwise}
		\end{cases}
	\]
	where $c_+ = \min_{u \in U^*} c_u$ and $c_- = \min_{v \in N(U^*)} c_v$.
\end{lemma}
\begin{proof}
	We argue for the case $w \geq 0$, with an analogous reasoning for the case $w < 0$. Calculations yield
	\begin{align*}
		\|z\|_c & = \sum_{v \in V} c_v |z_v| \geq \sum_{u \in U^*} c_u |z_u| \geq c_+ \sum_{u \in U^*} |z_u| \\
		& = c_+ \sum_{u \in U^*} z_u \geq c_+ \left(\sum_{u \in U^*} z_u - \sum_{v \in N(U^*)} z_v\right) = c_+ w,
	\end{align*}
	with the equality occurs when $z_v = 0$ for all $v \not\in U^*$.
\end{proof}

\subsection{Workload relaxation}

Even though our workload process takes the right form, we cannot immediately apply the framework by Meyn due to the fact that the processes $I_0$ and $\Delta_0$ are induced by $M$ and $A$, thus under some domain constraints, and moreover, the former is also under combinatorial constraints.

We first relax the integer constraints to obtain new processes $I_1$ and $\Delta_1$, which now may take real values, where $\Delta_1$ is a non-negative-valued process with i.i.d. increments, and $I_1$ is a process we can control, taking non-positive values. This induces the first relaxation of the workload process, given by
\[
	W_1(t+1) = W_1(t) - \delta + I_1(t) + \Delta_1(t).
\]

Then, while $\Delta_0$ is uniformly bounded by $\delta + 1$ due to the fact that exactly one item arrives at a time, $I_0$ is not uniformly bounded: its value is determined by the number of matchings at time $t$, which can be arbitrarily large, depending on the matching policy. Thus, we relax this constraint to obtain a new process $I_2$ which can take \emph{arbitrary} non-positive values.

With $\Delta_2 = \Delta_1$, this gives the second relaxation of the workload process, given by
\[
	W_2(t+1) = W_2(t) - \delta + I_2(t+1) + \Delta_2(t+1).
\]

Let $\eta_1$ and $\eta_2$ be the corresponding long-term average effective cost and minimising over all policies, we have $\eta_2^* \leq \eta_1^* \leq \eta_0^*$.

It is on the process $W_2$ that the framework of workload relaxation by Meyn applies.

\begin{theorem}[{\cite[Theorem 7.4.1 and Theorem 9.7.1]{Meyn2007}}] For the process $W_2$,
	\renewcommand{\theenumi}{\roman{enumi}}%
	\begin{enumerate}
		\item under a hedging-point policy $I_2(t+1) = \max(0, -\tau - W_2(t) - \Delta_2(t+1))$, it is always positive recurrent, and the stationary distribution $\pi_\tau$ associated with the hedging point $\tau$ is a translation of that when $\tau = 0$, meaning
		\[
			\pi_\tau (w) = \pi_0(\tau + w);
		\]
		\item the average cost $\eta_2$ is finite for all $\tau$, and is given by
		\[
			\eta_2 = \int_{\R} |w|_c \pi_\tau(w) \dd w;
		\]
		\item the minimum average cost $\eta_2^*$ can be obtained via a hedging point policy $I_2(t+1) = \max(0, -\tau - W_2(t) - \Delta_2(t+1))$, where the parameter $\tau$ is unique and solves the equation
		\[
			\P_{\pi_0} (W(t) \geq \tau) = \int_{\tau}^\infty \pi_0 (w) \dd w = \left(1 + \frac{c_+}{c_-}\right)^{-1}.
		\]
	\end{enumerate}
\end{theorem}

From the point $(ii)$ of the Theorem above, we see that \emph{any} choice of hedging point incurs a cost that is only $O(1)$ away from the minimum, where the regret term $O(1)$ is absolute. As such, even though it is generally hard to solve analytically for the optimal hedging point per the point $(iii)$, this poses no difficulties in implementation.

Moreover, it also means we can choose any hedging point to approximate $\eta_2^*$. A practical way to do so is by using the diffusion heuristic \cite[Definition 7.4.1 and Theorem 7.4.4]{Meyn2007}, where 
\[
	\tau = \frac{\sigma^2}{2\delta} \log \left(1 + \frac{c_+}{c_-}\right),
\]
where 
\[
	\sigma^2 := \E[(-\delta + \Delta_2(t))^2] = \E[\langle \omega^*, A(t) \rangle^2] = \mu(U^*) + \mu(N(U^*)).
\]
As we will see, this gives $\eta_2^* = c_- \tau + O(1)$, where $O(1)$ is absolute.

\begin{lemma}
	\label{lemma: bound on eta_2^*}
	We have that $\eta_2^* = c_- \tau + O(1)$ where the error term $O(1)$ is absolute.
\end{lemma}
\begin{proof}
	The idea is to construct a function $h$ satisfying Poisson inequality, namely
	\[
		\E[h(W_2(t)) - h(W_2(t-1)) \mid W_2(t-1) = w] = -|w|_c + c_- \tau + O(1).
	\]
	First, notice that by definition of $I_2(t) = \max(0, -\tau - W_2(t-1) - \Delta_2(t))$, we have that $W_2(t) \geq -\tau$ for all $t > 0$, so without loss of generality, we may assume that $W_2(t) \geq -\tau$ for all $t$, and it suffices to construct $h$ on $[-\tau, \infty)$.
	
	Moreover, when $W_2(t-1) + \Delta_2(t) \geq -\tau$, we have $I_2(t) = 0$, and
	\[
		W_2(t) - W_2(t-1) = -\delta + \Delta_2(t) \in [-1, 1],
	\]
	uniformly bounded. Now, assume that $h$ is $\mathcal{C}^2$ and piecewise $\mathcal{C}^3$ with uniformly bounded $h'''$, the regularity of $h$ implies that for $W_2(t-1) = w \geq -\tau$, we can write
	\[
		h(W_2(t)) - h(W_2(t-1)) = h'(w)[-\delta + \Delta_2(t)] + \frac{1}{2} h''(w) [-\delta + \Delta_2(t)]^2 + O(1).
	\]
	Taking expectation, we note that $\E[\Delta_2] = 0$ so in particular, 
	\[
		\E[h(W_2(t)) - h(W_2(t-1)) \mid W_2(t-1) = w] = -\delta h'(w) + \frac{\sigma^2}{2} h''(w) + O(1).
	\]
	It remains to construct $h$ such that
	\[
		-\delta h'(w) + \frac{\sigma^2}{2} h''(w) = -|w|_c + c_- \tau.
	\]
	
	To do so, we consider $h$ of the form 
	\[
		h(w) = \begin{cases}
			A_+ w^2 + B_+ w + C_+ + D_+ e^{\theta_+ w} & \text{ if } w \geq 0 \\
			A_- w^2 + B_- w + C_- + D_- e^{\theta_+ w} & \text{ if } -\tau \leq w < 0
		\end{cases},
	\]
	where $\theta_+ = \frac{2\delta}{\sigma^2} > 0$, so that the terms $C_+ + D_+ e^{\theta_+ w}$ and $C_- + D_- e^{\theta_+ w}$ are general solutions to the equation
	\[
		-\delta h'(w) + \frac{\sigma^2}{2} h''(w) = 0,
	\]
	which serve as correction terms to guarantee the regularity of $h$.
	
	On the interval $[0, \infty)$, we can assume without loss of generality that $C_+ = 0$. The third derivative is given by
	\[
		h'''(w) = D_+ \theta_+^3 e^{\theta_+ w},
	\]
	thus in order to have $h'''$ uniformly bounded, we must set $D_+ = 0$. Now we have
	\[
		-c_+ w + c_-\tau = -|w|_c + c_-\tau = -\delta (2A_+ w + B_+) + \frac{\sigma^2}{2} 2A_+,
	\]
	forcing
	\[
		A_+ = \frac{c_+}{2\delta}, B_+ = -\frac{1}{\delta} [c_- \tau - \sigma^2 A_+] = \frac{\sigma^2}{\delta^2} \frac{c_+}{2} - \frac{c_- \tau}{\delta}.
	\]
	
	Similarly, on the interval $[-\tau, 0)$, ignoring the term $C_- + D_- e^{\theta_+ w}$, we have
	\[
		c_- w + c_- \tau = -\delta (2A_- w + B_-) + \frac{\sigma^2}{2} 2A_-,
	\]
	forcing
	\[
		A_- = -\frac{c_-}{2\delta}, B_- = -\frac{1}{\delta} [c_- \tau - \sigma^2 A_-] = -\frac{\sigma^2}{\delta^2} \frac{c_-}{2} - \frac{c_- \tau}{\delta}.
	\]
	
	Continuity of $h''$ at $0$ gives $2A_+ = 2A_- + D_- \theta_+^2$, implying
	\[
		D_- = \frac{2(A_+ - A_-)}{\theta_+^2} = \frac{c_+ + c_-}{\delta \theta_+^2} = \frac{(\sigma^2)^2}{4\delta^3} (c_+ + c_-),
	\]
	which also gives continuity of $h'$ at $0$. For the continuity of $h$ at $0$, it suffices to choose an appropriate value for $C_-$.
	
	Finally, the third derivative of $h$ on the interval $[-\tau, 0)$ is given by
	\[
		h'''(w) = D_- \theta_+^3 e^{\theta_+ w} \leq D_- \theta_+^3 = \frac{2(c_+ + c_-)}{\sigma^2} = \frac{2(c_+ + c_-)}{\mu(U^*) + \mu(N(U^*))} = O(1),
	\]
	since we assume $\mu_n(U^*) + \mu_n(N(U^*))$ to be uniformly bounded away from $0$ for all $n$ large enough.
	
	With the existence of the function $h$, by telescope summing, we have
	\[
		\frac{1}{T} \sum_{t = 0}^{T-1} |W_2(t)|_c = c_- \tau + O(1) + \frac{\E[h(W_2(T)) - h(W_2(0))]}{T} \xrightarrow{T \to \infty} c_- \tau + O(1),
	\]
	and since this policy is optimal up to $O(1)$ regret, we have that $\eta_2^* = c_- \tau + O(1)$, as desired.
\end{proof}

\subsection{Bounding $\eta_1^*$}

Once we have identified a good approximation for the optimal hedging point, namely $\tau$, and a candidate for the minimum price, namely $c_- \tau$, the question now is what would happen if we use the same hedging policy for $W_1$. Specifically, do we also have the same bound, up to a constant term, for $\eta_1^*$?

The answer is yes, which is the subject of this Subsection.

For the process $W_2$, we see that the hedging policy with the hedging point $\tau$ is (almost) optimal, but we cannot apply this policy directly to $W_1$: it requires have $I_2(t+1) = -\tau -W_2(t)$ when $W_2(t) < -\tau$, essentially be as large as needed to bring $W_2(t+1)$ to roughly around $-\tau$. This is unrealistic for $W_1$, as the $I_1$ is bounded (though not uniformly), and in many case, it might occur that we cannot bring $W_1$ to $-\tau$ in one step.

Fortunately, it is not necessary to do so, for the increment from the ``demand'' process $\Delta_1$ is bounded and of zero mean, it also suffices that whenever $W_1(t) < -\tau$, we may have at least some fixed positive drift $\delta_1 > 0$, meaning $I_1(t+1) = \delta + \delta_1$, so that $W_1(t+1) - W_1(t)$ is roughly $\delta_1$ in expectation, and eventually it will be larger than $-\tau$.

In rigorous term, this is essentially the content of the next lemma.

\begin{lemma}
	\label{lemma: bound on eta_1^*}
	With
	\[
		\E[I_1(t)] = \begin{cases}
			0 & \text{ if } W_1(t-1) \geq -\tau \\
			\delta + \delta_1 & \text{ otherwise}
		\end{cases}
	\]
	we have $\eta_1^* = c_- \tau + O(1)$.
\end{lemma}
\begin{proof}
	The fact $\eta_1^* \geq \eta_2^* = c_- \tau + O(1)$ is precisely Lemma \ref{lemma: bound on eta_2^*}, so it suffices to show that $\eta_1^* \leq c_- \tau + O(1)$.
	
	The idea is again to construct a function $h$ satisfying Poisson inequality, namely
	\[
		\E[h(W_1(t)) - h(W_1(t-1)) \mid W_1(t-1) = w] = -|w|_c + c_- \tau + O(1).
	\]
	On the one hand, $W_1(t)$ can be smaller than $-\tau$, but on the other hand, we now have that the increment
	\[
		W_1(t) - W_1(t-1) = -\delta + I_1(t) + \Delta_1(t)
	\]
	is uniformly bounded, so in particular, for $h$ being $\mathcal{C}^2$ and piecewise $\mathcal{C}^3$ with uniformly bounded third derivative, we still have
	\[
		\E[h(W_2(t)) - h(W_2(t-1)) \mid W_2(t-1) = w] = -\delta h'(w) + \frac{\sigma^2}{2} h''(w) + O(1),
	\]
	thus it suffices to construct $h$ such that 
	\[
		\E[-\delta + I_1(t) \mid W_1(t) = w] h'(w) + \frac{\sigma^2}{2} h''(w) = -|w|_c + c_- \tau + O(1).
	\]
	
	We reuse the construction from the proof of Lemma \ref{lemma: bound on eta_2^*} and extend it to the whole real line. First, we have the boundary condition, notably
	\begin{align*}
		h''((-\tau)^+) 
		& = 2A_- + D_- \theta_+^2 e^{-\theta_+^2 \tau} = -\frac{c_-}{\delta} + 2(A_+ - A_-) e^{-\frac{2\delta}{\sigma^2} \frac{\sigma^2}{2\delta}\log\left(1 + \frac{c_+}{c_-}\right)} \\
		& = -\frac{c_-}{\delta} + \frac{c_+ + c_-}{\delta} \frac{1}{1 + \frac{c_+}{c_-}} = -\frac{c_-}{\delta} + \frac{c_+ + c_-}{\delta} \frac{c_-}{c_+ + c_-} = 0,
	\end{align*}
	and similarly
	\begin{align*}
		h'((-\tau)^+)
		& = -2A_- \tau + B_- + D_- \theta_+ e^{-\theta_+^2 \tau} \\
		& = \frac{c_-}{\delta} \tau - \frac{c_-}{2} \frac{\sigma^2}{\delta^2} - \frac{c_- \tau}{\delta} + \frac{c_-}{\delta} \frac{1}{\theta} = 0.
	\end{align*}
	Furthermore, on $(-\infty, -\tau)$, $h$ should satisfy that 
	\[
		\delta_1 h'(w) + \frac{\sigma^2}{2} h''(w) = c_- w + c_- \tau.
	\]
	
	As did Bu\v{s}i\'{c} and Meyn \cite[Eq (36)]{Busic2015}, for $w < -\tau$, we let
	\[
		h(w) = h(-\tau) + \frac{c_-}{\delta_1} \left[\frac{1}{2}(w + \tau)^2 + \frac{1}{\theta_-} (w + \tau) + \frac{1}{\theta_-^2} \left(1 - e^{\theta_- (w + \tau)}\right)\right]
	\]
	for some fixed $\theta_- > 0$. Then, calculations yield $h'((-\tau)^-) = h''((-\tau)^-) = 0$, and the continuity of $h$ at $-\tau$ is immediate. Finally, we have
	\begin{align*}
		\delta_1 h'(w) + \frac{\sigma^2}{2} h''(w)
		= & \delta_1 \frac{c_-}{\delta_1} \left[(w + \tau) + \frac{1}{\theta_-} - \frac{e^{\theta_- (w + \tau)}}{\theta^-}\right] \\
		& + \frac{\sigma^2}{2} \frac{c_-}{\delta_1} \left[1 - e^{\theta_- (w + \tau)}\right] \\
		= & c_- (w + \tau) + \left[\frac{c_-}{\theta_-} + \frac{\sigma^2}{2} \frac{c_-}{\delta_1}\right] \left[1 - e^{\theta_- (w + \tau)}\right] \\
		= & c_- (w + \tau) + O(1),
	\end{align*}
	as desired.
\end{proof}

This finishes the lower bound on $\eta_1^*$. Eventually we could bound $\eta_0^*$ in a similar way, but that would require controlling the process $I_0$ with respect to the combinatorial constraints from the original matching model. Instead of that, we will bound $\eta^*$ directly, and show that $\eta^* = c_- \tau + O(1)$ by constructing an explicit matching policy. This is the subject of the next Section.
	\section{Upper bound}
\label{section: upper bound}

In the previous Section, we have identified a good threshold $\tau$ and a lower bound on the minimum cost, with a ``certificate'' given by the function $h$. In this Section, we realise this lower bound up to absolute $O(1)$ regret by constructing a matching policy and a function $f$ acting as a ``certificate'' for its long-term average cost.

In this Section, unless state otherwise, we write $Z(t-1) = z$ and $W(t-1) = w$, and write $W$ and $I$ for $W_0$ and $I_0$.

\subsection{Preliminary construction of $f$}

The idea is to find a function $f$ that satisfies Poisson's inequality, meaning 
\[
	\E[f(Z(t)) - f(Z(t-1)) \mid Z(t-1) = z] \leq -\|z\|_c + c_- \tau + O(1).
\]

Note that we already have the function $h$ from the proof of Lemma \ref{lemma: bound on eta_2^*} and Lemma \ref{lemma: bound on eta_1^*}, which satisfies
\[
	\E[h(W_1(t)) - h(W_1(t-1)) \mid W_1(t-1) = w] = -|w|_c + c_- \tau + O(1).
\]
Now consider $f(z) = h(\langle \omega^*, z\rangle) + K[\|z\|_c - |\langle \omega^*, z, \rangle|_c]^2$, we have
\begin{align*}
	f(Z(t)) - f(Z(t-1))
	= & h(W(t)) - h(W(t-1)) \\
	& + 2K[\|Z(t-1)\|_c - |W(t-1)|_c][\varepsilon_z - \varepsilon_w] \\
	& + K[\varepsilon_z - \varepsilon_w]^2
\end{align*}
where $\varepsilon_z = \|Z(t)\|_c - \|Z(t-1)\|_c$ and $\varepsilon_w = |W(t)|_c - |W(t-1)|_c$. By our assumption that exactly one item arrives at a time and the definition of $\omega^*$, we have that $|\varepsilon_z| = |\varepsilon_w| = 1$ for all $t$.

\emph{If} we can find a matching policy that, for all matching models $(G, \mu_n)$ with $n$ sufficiently large, guarantees
\begin{equation}
	\label{eq: idleness condition}
	\E[I(t)] = \begin{cases}
		0 & \text{ if } W(t) \geq -\tau \\
		\delta + \delta_1 & \text{ otherwise}
	\end{cases}
\end{equation}
and
\begin{equation}
	\label{eq: drift condition}
	\E[\varepsilon_z - \varepsilon_w \mid Z(t-1)] \leq -\varepsilon
\end{equation}
for some absolute $\varepsilon > 0$, then for $K = \frac{1}{2\varepsilon}$, we have $K[\varepsilon_z - \varepsilon_w]^2 = O(1)$, and taking expectation, we obtain
\begin{align*}
	& \E[f(Z(t)) - f(Z(t-1)) \mid Z(t-1)] \\
	\leq & \E[h(W(t)) - h(W(t-1)) \mid W(t-1)] \\
	& - (\|Z(t-1)\|_c - |W(t-1)|_c) + O(1) \\
	\leq & (-|W(t-1)|_c + c_- \tau + O(1)) \\
	& - (\|Z(t-1)\|_c - |W(t-1)|_c) + O(1) \\
	\leq & -\|Z(t-1)\|_c + c_- \tau + O(1),
\end{align*}
for all $n$ sufficient large, as desired.

In summary, this gives two conditions to be fulfilled for our policy construction, namely \eqref{eq: idleness condition} and \eqref{eq: drift condition}.

\subsection{Boundary problem}

However, there is one technical issue before we can proceed to the policy construction, usually called the boundary problem in workload relaxation.

To illustrate, consider a simple case of the buffer $Z(t-1)$ after time $t-1$ but before the arrivals at time $t$. Assume that there are some class-$v$ items for some $v \in V$ and nothing else, meaning $Z_u(t) = 0$ for all $u \in V \setminus \{v\}$.

Depending on whether $v \in N$ or not, some matching types involving class $v$ might not be permitted at time $t$ due to the need for idleness $I(t) = 0$. However, assume still that all matching types are allowed, then we may expect the expected decrease in cost due to the matchings to be given by $c_v \left(\mu(N(\{v\})) - \mu(\{v\})\right)$.

Per Assumption, this is at least $c_v \delta_0$; one may easily construct an example where this is equality. $\delta_0$ is required to be absolute, but it may also be very small.

On the other hand, the expected \emph{increase} in cost due to the arrivals of class-$u$ items where $u \not\in \{v\} \cup N(\{v\})$ is given by $\sum_{u \not\in \{v\} \cup N(\{v\})} c_u \mu_u$, which can be larger than $\delta_0$.

A special case of this scenario is when $c_u = 1$ for all $u \in V$, then the two terms are $\mu(N(\{v\})) - \mu(\{v\})$ and $1 - \mu(\{v\}) - \mu(N(\{v\}))$. One may construct an example where the former is arbitrarily close to $0$ whilst the latter is arbitrarily close to $1$.

In these cases, it is impossible to guarantee the drift $\E[\varepsilon_z \mid Z(t-1)] < 0$, let alone Condition \eqref{eq: drift condition}. This is the boundary problem: the fact that even with an inherent mechanism to induce a negative drift, it is not sufficient to compensate for the potential positive drift near the boundary of the state space.

A solution to this problem is to realise that we may replace $\|Z\|_c$ and $|W|_c$ by some approximations up to $O(1)$ which allows us to make the positive near the boundary arbitrarily small, whilst still making the reasoning in the previous Subsection possible.

In particular, as it was done in the bipartite case \cite{Busic2015}, for some fixed $\beta > 0$ to be specified later, we consider $\tilde{Z} = (\tilde{Z}_u)_{u \in V}$ where
\[
	\tilde{Z}_u = Z_u + \beta \left(e^{-\frac{Z_u}{\beta}} - 1\right).
\]

This modification has some properties:
\begin{itemize}
	\item We have $\tilde{Z}_u \geq 0$, so like we have done so far with $Z_u$, we can write $\|\tilde{Z}\|_c = \sum_{u \in V} c_u Z_u$;
	\item Approximating the queue length, and thus the drift: let $\tilde{\varepsilon}_z = \|\tilde{Z}(t)\|_c - \|\tilde{Z}(t-1)\|_c$, we can bound $\tilde{\varepsilon}_z - \varepsilon_z$. Suppose for instance that there is a class-$u$ item arriving and not getting immediately matched, then
	\begin{align*}
		\tilde{\varepsilon}_z - \varepsilon_z 
		& = c_u \beta\left(e^{-\frac{z_u + 1}{\beta}} - e^{-\frac{z_u}{\beta}}\right) = c_u \beta e^{-\frac{z_u}{\beta}} \left(e^{-\frac{1}{\beta}} - 1\right) \\
		& \geq -c_u e^{-\frac{z_u}{\beta}},
	\end{align*}
	and similarly, if a class-$u$ gets matched due to the arrival of some item, then
	\begin{align*}
		\tilde{\varepsilon}_z - \varepsilon_z
		& = c_u \beta\left(e^{-\frac{z_u - 1}{\beta}} - e^{-\frac{z_u}{\beta}}\right) = c_u \beta e^{-\frac{z_u}{\beta}} \left(e^{\frac{1}{\beta}} - 1\right) \\
		& \geq c_u e^{-\frac{z_u}{\beta}}.
	\end{align*}
	This means that if for class $u$ such that $z_u > 0$, if class-$u$ items in the buffer are more likely getting matched than arriving, then $\E[\tilde{\varepsilon}_z - \varepsilon_z \mid A] \leq 0$, where $A$ is the event that the arriving item is of class in $U \cup N(U)$ with $U = \{u \mid z_u > 0\}$ being the buffer's support. Moreover, $|\tilde{\varepsilon}_z - \varepsilon_z| \leq \|c\|_\infty$.	
	
	\item Control of positive drift near the boundary: for $u$ such that $Z_u = 0$, if a class-$u$ item arrives, it will increase the cost, but the increment can be made arbitrarily small by choosing $\beta$ sufficiently large. This will be described in more details in the next Subsection.
\end{itemize}

This in turns will modify \eqref{eq: drift condition}. In particular, for some $\beta$ suitably chosen, we will now need to ensure
\begin{equation}
	\label{eq: drift equation modified}
	\E[\tilde{\varepsilon}_z - \varepsilon_w \mid Z(t-1)] \leq -\varepsilon
\end{equation}
for some $\varepsilon > 0$ absolute.

Finally, we make one last modification to \eqref{eq: drift condition} by guaranteeing \eqref{eq: drift equation modified} only for all $Z(t-1) = z$ such that $\|z\|_c - |w|_c$ is not smaller than some threshold $\hat{z}$ not depending on $\delta$. This still allows the last part of the argument in the previous Subsection, at the expense of a possibly larger constant in the $O(1)$ term.

Indeed, we have seen that $|\|z\|_c - \|\tilde{z}\|_c| \leq \|c\|_\infty$. Together with $|\varepsilon_z - \varepsilon_w| = O(1)$, this gives $|\tilde{\varepsilon}_z - \varepsilon_w| = O(1)$.

Now take $f(z) = h(w) + K[\|\tilde{z}\|_c - \tilde{w}]^2$ with $K = \frac{1}{2\varepsilon}$, there are two cases.
\begin{itemize}
	\item If $\|z\|_c - |w|_c \leq \hat{z}$, then we have $f(z) = h(w) + O(1)$, which, together with the construction of $h$, implies 
	\[
		\E[f(Z(t)) - f(Z(t-1)) \mid Z(t-1) = z] \leq -\|z\|_c + c_- \tau + O(1).
	\]
	\item Otherwise, repeating the calculation from the previous Subsection
	\begin{align*}
		f(Z(t)) - f(Z(t-1))
		= & h(W(t)) - h(W(t-1)) \\
		& + 2K[\|\tilde{Z}(t-1)\|_c - \tilde{W}(t-1)][\tilde{\varepsilon}_z - \varepsilon_w] \\
		& + K[\tilde{\varepsilon}_z - \varepsilon_w]^2.
	\end{align*}
	Taking expectation, using the construction of $h$, \eqref{eq: drift equation modified} and the previous paragraph, we have
	\begin{align*}
		& \E[f(Z(t)) - f(Z(t-1)) \mid Z(t-1) = z] \\
		\leq & -|W(t-1)|_c - (\|\tilde{Z}(t-1)\|_c - |W(t-1)|_c) + O(1) \\
		\leq & -\|\tilde{Z}(t-1)\|_c + O(1),
	\end{align*}
	as desired.
\end{itemize}

\subsection{Condition \eqref{eq: drift equation modified} when $W(t-1) \geq -\tau$}

\subsubsection{Three possibilities}

When $W(t-1) \geq -\tau$, Condition \eqref{eq: idleness condition} dictates that $I(t) = 0$, so no matchings between items of classes in $N$ and in $V \setminus U^*$ are allowed. At the same time, we need to guarantee \eqref{eq: drift equation modified}, which constitutes the main difficulty in policy construction.

Denote
\begin{gather*}
	\|z\|_{u, c} = \sum_{u \in U^*} c_u |z_u|, \|z\|_{n, c} = \sum_{u \in N} c_u |z_u|, \|z\|_{r, c} = \sum_{u \in R} c_u |z_u|,
\end{gather*}
since $V = U^* \sqcup N \sqcup R$, we have $\|z\|_c = \|z\|_{u, c} + \|z\|_{n, c} + \|z\|_{r, c}$. For convenience, define
\begin{gather*}
	\varepsilon_{u, z} = \|Z(t)\|_{u, c} - \|Z(t-1)\|_{n, c}, \varepsilon_{n, z} = \|Z(t)\|_{n, c} -\|Z(t-1)\|_{n, c}, \\
	\varepsilon_{r, z} = \|Z(t)\|_{n, c} - \|Z(t-1)\|_{r, c},
\end{gather*}
so that $\varepsilon_z = \varepsilon_{u, z} + \varepsilon_{n, z} + \varepsilon_{r, z}$.

Now let
\begin{align*}
	\hat{z} 
	& = 1 + \|c\|_1 + c_+|U^*| + c_-|N|\\
	& = 1 + \sum_{u \in U^*} (c_u + c_+) + \sum_{u \in N} (c_u + c_-) + \sum_{u \in R} c_u.
\end{align*}

If $w = \langle \omega^*, z \rangle = \sum_{u \in U^*} z_u - \sum_{u \in N} c_u z_u \geq 0$, by definition, we have
\[
	|w|_c = c_+ \left(\sum_{u \in U^*} |z_u| - \sum_{u \in N} c_u |z_u|\right) \geq c_+ \sum_{u \in U^*} |z_u| - \sum_{u \in N} c_u |z_u|,
\]
implying
\[
	\|z\|_c - |w|_c \leq \left[\sum_{u \in U^*} (c_u - c_+) |z_u|\right] + \left[\sum_{u \in N} (c_u + c_+) |z_u|\right] + \sum_{u \in R} c_u |z_u|.
\]
Since $\|z\|_c - |w|_c \geq \hat{z}$, either $z_u > 0$ for some $u \in R$, or $z_u = 0$ for all $u \in R$. In the latter case, we will have $z_u > 0$ for some $u \in U^* \cup N$. But since $w = \sum_{u \in U^*} z_u - \sum_{u \in N} z_u \geq 0$, if $z_u > 0$ for some $u \in N$, we also forcibly have $z_v > 0$ for some $v \in U^*$.

So in sum, there are two possibilities: $z_u > 0$ either for some $u \in R$ or for some $u \in U^*$ (or both).

Similarly, if $-\tau \leq w < 0$, by definition, we have
\[
	|w|_c = c_- \left(\sum_{u \in N} c_u |z_u| - \sum_{u \in U^*} |z_u|\right) \geq c_-\sum_{u \in N} |z_u| - \sum_{u \in U^*} c_u |z_u|,
\]
implying 
\[
	\|z\|_c - |w|_c \leq \left[\sum_{u \in U^*} (c_u + c_-) |z_u|\right] + \left[\sum_{u \in N} (c_u - c_-) |z_u|\right] + \sum_{u \in R} c_u |z_u|.
\]
Here, when $\|z\|_c - |w|_c \geq \hat{z}$, there are there possibilities: $z_u > 0$ either for some $u \in R$, for some $u \in U^*$, or for some $u \in N$ \emph{such that} $c_u > c_-$ (or any combinations of the three).

\subsubsection{Preliminary bounds}

Now we see how to induce \eqref{eq: drift equation modified}. Let $U = \{u \mid z_u > 0\}$. First we bound the positive drift given by the arrivals of class-$u$ items with $z_u = 0$.

Upon the arrival of such an item, we have
\begin{align*}
	\|\tilde{Z}(t)\|_c - \|\tilde{Z}(t-1)\|_c 
	& = c_u \left[1 + \beta\left(e^{-\frac{1}{\beta}} - 1\right)\right] \\
	& \leq c_u\left[1 + \beta\left(1 -\frac{1}{\beta} + \frac{1}{\beta^2}- 1\right)\right] = \frac{c_u}{\beta}.
\end{align*}
So in particular, $\E[\tilde{\varepsilon}_z \mid A^c] \leq \frac{\|c\|_\infty}{\beta}$.

Then we may restrict ourselves to the event $A$, meaning an arrival of an item whose class is in $U \cup N(U)$. In what follows, we denote by $A_u$, $A_r$, and $A_n$ the event $A$ \emph{and} $z_u > 0$ either for some $u \in U^*$, for some $u \in R$, and for some $u \in N$, respectively.
\begin{itemize}
	\item When $z_v > 0$ for some $v \in U^*$, if we can match $u$ with a newly arriving item, our policy will match it.
	
	Let $U_u = U \cap U^* = \{u \in U^* \mid z_u > 0\}$, which, as a subset of $U^*$, is independent and non-empty. Since all matching types between $U^*$ and $N$ are allowed, we have that $z_v = 0$ for all $v \in N(U_u)$. Per Assumption, we have $\mu(N(U_r)) - \mu(U_u) \geq \delta_0$, implying that
	\[
		\E[\tilde{\varepsilon}_{u, z} \mid A_u \wedge Z(t-1)] \leq -c_+ \delta_0.
	\]
	
	\item When $z_v > 0$ for some $v \in R$, the challenge is to show that in expectation, there are matchings despite all the edges between $N$ and $V \setminus U^*$ being forbidden. To this end, consider the support in $R$, meaning the set $U_r = \{u \in R \mid z_u > 0\}$. Since all matching types within $R$ are still allowed, $U_r$ is an independent set, and $z_v = 0$ for all $v \in N(U_r) \cap R$.
	
	Per Assumption, we have
	\[
		\mu(N(U_r)) - \mu(U_r) \geq \delta_0.
	\]
	Let us split $N(U_r) = N_r \sqcup N_n$ where $N_r = N(U_r) \cap R$ and $N_n = N(U_r) \cap N$ (note that $N(U_r) \cap I = \emptyset$ and $U_r \cap N = \emptyset$).
	
	Now consider the set $U' = I \sqcup U_r$, we have $N(U') = N \cup N_r$ and $U'$ to be a non-empty independent set. Since $U' \neq U$, per Assumption, we have
	\begin{align*}
		\delta_0 \leq \mu(N(U')) - \mu(U') 
		& \leq \mu(N) + \mu(N_r) - \mu(U^*) - \mu(U_r) \\
		& = \delta + \mu(N_r) - \mu(U_r),
	\end{align*}
	implying $\mu(N_r) - \mu(U_r) \geq \delta_0 - \delta$. Denote $c_0 = \min_{u \in R} c_u$, this gives
	\[
		\E[\tilde{\varepsilon}_{r, z} \mid A_r \wedge Z(t-1)] \leq -c_0 (\delta_0 - \delta)
	\]
	
	\item When $z_v > 0$ for some $v \in N$, we have a similar challenge as in the previous case, except that we do not have the analogue of $N_r$ to have more matchings than $\delta$ on average. The only matching types allowed under idleness, meaning $I(t) = 0$, are the one between $N$ and $U^*$, and per Assumption, we have $\mu(U^*) - \mu(N) = -\delta < 0$.
	
	More specifically, upon the arrival of a class-$u$ item where $u \in U^*$, our policy will match it with a class-$v$ item such that
	\[
		c_v = \max_{v' \in N({u}) \wedge z_{v'} > 0} c_{v'}.
	\]
	
	Let $N_u = U \cap N = \{u \in N \mid z_u > 0\}$, wherefore we take a decomposition $N_u = N_1 \sqcup N_2$ with $N_1 = \{u \in N \mid z_u > 0 \wedge c_u > c_-\}$ and $N_2 = \{u \in N \mid z_u > 0 \wedge c_u = c_-\}$. Matchings with items whose class is in $N_1$ is preferred per our policy, and we will show that there are more matchings than arrivals to these classes on average.
	
	Consider the set $U_1 = U^* \cap N(N_1)$ and $U_1^c = U^* \setminus U_1$, which is an independent set.
	
	\begin{itemize}
		\item 
		Assume first that $N_1$ is not empty, so $U_1^c$ is a strict subset of $U^*$.
		\begin{itemize}
			\item 
			Assume that $U_1^c$ is non-empty, then per Assumption, we have that
			\begin{align*}
				\delta_0 
				& \leq \mu(N(U_1^c)) - \mu(U_1^c) \\
				& \leq \mu(N \setminus N_1) - \mu(U^* \setminus U_1) \\
				& = (\mu(N) - \mu(N_1)) - (\mu(U^*) - \mu(U_1)) \\
				& = \delta + (\mu(U_1) - \mu(N_1)),
			\end{align*}
			implying $\mu(U_1) - \mu(N_1) \geq \delta_0 - \delta$. An arriving of class in $U_1$ will be matched with another item of class in $N_1$, so we indeed have more matchings than arrivals to the classes in $N_1$ on average.
			
			This may not come for free but at the possible expense of depriving matchings from the items of classes in $N_2$. However, this penalty can be bounded effectively. Denote $U_2 = N(N_2) \cap U_1^c$, we have
			\[
			U_1 \sqcup U_2 = U^* \cap N(N_u)
			\]
			which implies
			\[
			\mu(N_2) - \mu(U_2) = \mu(N_u) - \mu(U^* \cap N(N_u)) - \left[\mu(U_1) - \mu(N_1)\right].
			\]
			Repeating the same argument with $U_1$ above, we have $U^* \setminus N(N_u)$ is an independent set, so if it is non-empty, by Assumption,
			\begin{align*}
				\delta_0 
				& \leq \mu(N(U^* \setminus N(N_u))) - \mu(U^* \setminus N(N_u)) \\
				& \leq \mu(N \setminus N_u) - \mu(U^* \setminus N(N_u)) \\
				& \leq \mu(N) - \mu(N_u) - \left[\mu(U^*) - \mu(U^* \cap N(N_u))\right] \\
				& = \delta - \left[\mu(N_u) - \mu(U^* \cap N(N_u))\right],
			\end{align*}
			which implies $\mu(N_u) - \mu(U^* \cap N(N_u)) \leq \delta - \delta_0$.
			
			If it is empty, then $N(N_u) = U^*$ and
			\[
				\mu(N_u) - \mu(U^* \cap N(N_u)) \leq \mu(N) - \mu(U^*) = \delta.
			\]
			
			Regardless, it implies $\mu(N_2) - \mu(U_2) \leq 2\delta - \delta_0$. We have
			\[
				\E[\tilde{\varepsilon}_{n, z} \mid A_n \wedge Z(t-1)] \leq c_- \left(2\delta - \delta_0\right) + (c_- + \Delta c_-) \left(\delta - \delta_0\right),
			\]
			where $\Delta c_- = -c_- + \min\{c_u > c_- \mid u \in N\} > 0$, with the convention that $\Delta c_- = 0$ if $c_u = c_-$ for all $u \in N$.
			
			\item Now when $U_1^c$ is empty, we have $U_1 = U^*$. This contributes to $\E[\tilde{\varepsilon}_{n, z}]$ at most
			\begin{align*}
				& \E[\tilde{\varepsilon}_{n, z} \mid A_n \wedge Z(t-1)] \\
				\leq & (c_- + \Delta c_-) \left(\mu(N_1) - \mu(U^*)\right) + c_- \mu(N_2) \\
				= & (c_- + \Delta c_-) \left(\mu(N_1) - \mu(N) + \delta\right) + c_- \mu(N_2).
			\end{align*}
			$N_1$ is a strict subset of $N$ by definition. If $N_2$ is empty, then this quantity can be bounded from above by
			\[
				(c_- + \Delta c_-) \left(-\mu_0 + \delta\right).
			\]
			If $N_2$ is non-empty, then it can also be bounded from above by
			\[
				(c_- + \Delta c_-)\delta - \mu_0 \Delta c_-.
			\]
		\end{itemize}
		\item Now assume that $N_1$ is empty. We might not be able to guarantee negative drift anymore, but when this happens, we will have $z_v > 0$ for some $v \in U^*$ or some $v \in R$ wherefore we do have strict negative drift. Our goal now is to show that the drift, even when positive, is small.
		
		In particular, we now have $N_2 \neq \emptyset$, and repeat an argument similar to the above with $N_1$ and $N_u$. Consider the set $U_2 = N(N_2) \cap U^*$ and $U_2^c = U^* \setminus U_2$; this notation is consistent with the one above, since we can say that $U_1 = \emptyset$ so $U_1^c = U^*$. $U_2$ is non-empty and is independent.
		
		\begin{itemize}
			\item If $U_2 \subsetneq U^*$, then $U_2^c$ is also non-empty and independent. Per Assumption, we have
			\begin{align*}
				\delta_0 
				& \leq \mu(N(U_2^c)) - \mu(U_2^c) \\
				& \leq \mu(N \setminus N_2) - \mu(U^* \setminus U_2) \\
				& = \mu(N) - \mu(N_2) - \left[\mu(U^*) - \mu(U_2)\right] \\
				& = \delta - \left[\mu(N_2) - \mu(U_2)\right],
			\end{align*}
			so we also have more matchings than arriving items of classes in $N_2$. In particular, we have
			\[
				\E[\tilde{\varepsilon}_{n, z} \mid A_n \wedge Z(t-1)] \leq c_- (\delta - \delta_0).
			\]
			
			\item If $U_2 = U^*$, then we have
			\[
				\mu(N_2) - \mu(U_2) = \mu(N_2) - \mu(U^*) = \mu(N_2) - \mu(N) + \delta \leq \delta,
			\]
			which means
			\[
				\E[\tilde{\varepsilon}_{n, z} \mid A_n \wedge Z(t-1)] \leq c_- \delta
			\]
		\end{itemize}
	\end{itemize}	
\end{itemize}

Last but not least, let us bound $\varepsilon_w$. Denote $\Delta W = W(t) - W(t-1) \in \{-1, 0, 1\}$, we have
\begin{align*}
	\E[\varepsilon_w \mid W(t-1) \geq 1]
	= & c_+ \left[\P(\Delta W = 1 \mid W(t-1) \geq 1)\right. \\
	& - \left.\P(\Delta W = -1 \mid W(t-1) \geq 1)\right] = -c_+ \delta.
\end{align*}
And similarly, we have
\[
	\E[\varepsilon_w \mid W(t-1) \leq -1] = c_- \delta,
\]
and
\[
	\E[\varepsilon_w \mid W(t-1) = 0] = c_+ \mu(U^*) + c_- \mu(N),
\]
so we can say that in all cases, $\E[\varepsilon_w] \geq -c_+ \delta$.
\subsubsection{Final bound}

Now let us put all these bounds together. From the previous Subsection, we have
\begin{gather*}
	\E[\tilde{\varepsilon}_z - \varepsilon_w \mid Z(t-1) = z \wedge W(t-1) \geq 0] \\
	\leq -\min\left\{c_+ \delta_0, c_0 (\delta_0 - \delta)\right\} + c_- \delta + \frac{\|c\|_\infty}{\beta} + c_+ \delta,
\end{gather*}
and, when $\Delta c_- > 0$, 
\begin{gather*}
	\E[\tilde{\varepsilon}_z - \varepsilon_w \mid Z(t-1) = z \wedge -\tau \leq W(t-1) < 0] \\ \leq -\min\left\{c_+ \delta_0, c_0 (\delta_0 - \delta), c_- \left(\delta_0 - 2\delta\right) + (c_- + \Delta c_-) \left(\delta_0 - \delta\right), \right.\\
	\left. (c_- + \Delta c_-)\delta - \mu_0 \Delta c_-\right\} + c_- \delta + \frac{\|c\|_\infty}{\beta} + c_+ \delta,
\end{gather*}
whilst when $\Delta c_- = 0$, $N_1$ must be empty (cf. last Subsection), so we have
\begin{gather*}
	\E[\tilde{\varepsilon}_z - \varepsilon_w \mid Z(t-1) = z \wedge -\tau \leq W(t-1) < 0] \\ \leq -\min\left\{c_+ \delta_0, c_0 (\delta_0 - \delta)\right\} + c_- \delta + \frac{\|c\|_\infty}{\beta} + c_+ \delta.
\end{gather*}

Now we consider all $n$ large enough so that
\begin{itemize}
	\item for some absolute $\varepsilon_0 > 0$, we have $\delta_0 - 2\delta_n \geq \varepsilon_0$, and
	\item if $\Delta c_- > 0$, then $\delta_n \leq \frac{\mu_0 \Delta c_-}{2(c_- + \Delta c_-)}$.
\end{itemize}
Then we have 
\begin{gather*}
	c_0 (\delta_0 - \delta) \geq c_0 \varepsilon_0, \\
	c_- \left(\delta_0 - 2\delta\right) + (c_- + \Delta c_-) \left(\delta_0 - \delta\right) \geq c_- \varepsilon_0, \\
	(c_- + \Delta c_-)\delta - \mu_0 \Delta c_- \geq \frac{\mu_0 \Delta c_-}{2}
\end{gather*}
if $\Delta c_- > 0$.

Let $\varepsilon > 0$ be absolute and chosen so that $\varepsilon \leq \frac{c_0 \varepsilon_0}{4}$ and if $\Delta c_- > 0$, then $\varepsilon \leq \frac{\mu_0 \Delta c_-}{8}$. Amongst all the $n$'s above, consider now all $n$ sufficiently large so that $\delta_n \leq \frac{\varepsilon}{c_-}$ and $\delta_n \leq \frac{\varepsilon}{c_+}$. Furthermore, choose $\beta \geq \frac{\|c\|_\infty}{\varepsilon}$, we have
\[
	\E[\tilde{\varepsilon}_z - \varepsilon_w \mid Z(t-1) = z] \leq -4\varepsilon + 3\varepsilon = -\varepsilon,
\]
guaranteeing Condition \eqref{eq: drift equation modified} for all $\|z\|_c - |w|_c \geq \hat{z}$, as desired.

\subsection{Condition \eqref{eq: drift equation modified} when $W(t-1) < -\tau$}

We have seen from the previous section that $\E[\tilde{\varepsilon}_z \mid Z(t-1) \wedge W(t-1) \geq -\tau] < 0$ for all $\|z\|_c - |w|_c \geq \hat{z}$. When $W(t-1) < -\tau$, we allow $I(t) > 0$, so all matching types are permitted, meaning we necessarily have
\[
	\E[\tilde{\varepsilon}_z \mid Z(t-1) \wedge W(t-1) < -\tau] \leq \E[\tilde{\varepsilon}_z \mid Z(t-1) \wedge W(t-1) \geq -\tau] < 0.
\]
As such, our policy only needs to guarantee that $\E[I(t)] = \delta + \delta_1$, for this would imply that $\E[\varepsilon_w] = -c_-\delta_1 < 0$ and Condition \eqref{eq: drift equation modified} would be consequently satisfied.

As $W(t-1) = w = \sum_{u \in U^*} z_u - \sum_{u \in N} z_u < -\tau$, we have $\sum_{u \in N} z_u > \tau$. Now consider the set $N_u = U \cap N = \{u \in N \mid z_u > 0\}$ as before, as well as its neighbourhood $N(N_u)$. There are two cases.
\begin{itemize}
	\item There is some vertex $v \in N(N_u)$ such that $z_v > 0$, which may also occur as we forbid the matchings between $N$ and $N \cup R$ when $W \geq -\tau$. However, these are the only possible matchings of this case, meaning that we have $v \in N \cup R$, since the matchings between $N$ and $U^*$ are never forbidden. As $v \in N \cup R$, a type-$\{u, v\}$ matching will increase $W$ by $1$. To obtain $\E[I(t)] = \delta + \delta_0$, we pick such a matching, and realise it with probability $\delta + \delta_0$. In order for this to be a probability, we will consider $n$ sufficiently large so that $\delta < 1$, and fix $0 < \delta_0 < 1 - \delta$ sufficiently small.
	
	\item For all $v \in N(N_u)$, we have $z_v = 0$. This would imply in particular that $N_u$ is an independent set. $N_u$ is a subset of $N$, thus $N_u \neq U^*$, and $N_u$ is non-empty, so by Assumption, we have $\mu(N(N_u)) - \mu(N_u) \geq \delta_0$.
	
	Not all of these matchings will increase $W$, but only the matchings between items of classes in $N_u$ and in $N \cup R$, meaning we have to exclude the matchings between $N_u$ and $U^*$. To this, write $U_2 = N(N_u) \cap U^*$ and $U_3 = U^* \setminus U$.
	
	Now, consider the set $U' = U_3 \cup N_u$, which is a non-empty independent set differing from $U^*$ by construction. Per Assumption, we have $\mu(N(U')) - \mu(U') \geq \delta_0$.
	
	At the same time, we have $N(U') \subset N \cup \left[N(N_u) \cap R\right]$ and $U_3 \cap N_u = \emptyset$, so 
	\begin{align*}
		\delta_0 
		& \leq \mu(N(U')) - \mu(U') \\
		& \leq \mu(N) + \mu(N(N_u) \cap R) - \left[\mu(U_3) + \mu(N_u)\right] \\
		& = \left[\mu(N) - \mu(U_3)\right] + \mu(N(N_u) \cap R) - \mu(N_u) \\
		& = \mu(U_2) + \delta + \mu(N(N_u) \cap R) - \mu(N_u) \\
		& = \delta + \mu(N(N_u) \cap (N \cup R)) - \mu(N_u),
	\end{align*}
	implying $\mu(N(N_u) \cap (N \cup R)) \geq \delta_0 - \delta$, so per Asssumption, with some strictly positive probability, there will be a possible matching between $N$ and $R$, which will increase $W$ by $1$. When this occurs, we will realise it with some probability $\frac{\delta + \delta_1}{\mu(N(N_u) \cap (N \cup R)) - \mu(N_u)}$ as to make sure that $\E[I(t)] = \delta + \delta_1$.
	
	Of course, this will require choosing $\delta_1$ so that
	\[
		\delta + \delta_1 \leq \mu(N(N_u) \cap (N \cup R)) - \mu(N_u).
	\]
	For this, from the inequality above, we also see that it suffices to choose $\delta_1 \leq \delta_0 - 2\delta$. Moreover, from the previous Subsection, for $n$ sufficiently large, it suffices to choose $\delta_1 \leq \varepsilon_0$ absolutely.
\end{itemize}

This finishes the proof of upper bound, and thus that of Theorem \ref{theorem: main theorem}.
	\section{Bottleneck construction}
\label{section: bottleneck}

From the previous Section, our policy is as follows: let $Z(t-1) = z$ be the buffer stte before the arrival. Upon the arrival of a class-$u$ item at time $t$, 
\begin{itemize}
	\item If $W(t-1) \geq -\tau$,
	\begin{itemize}
		\item if $u \in R$, match it with a class-$v$ item with $v \in R$ if possible, otherwise do nothing;
		\item if $u \in U^*$, match it with a class-$v$ item such that
		\[
			c_v = \max_{v' \in N \wedge z_v > 0} c_v'
		\]
		if possible, otherwise do nothing.
		\item if $u \in N$, match it with a class-$v$ item such that $v \in U^*$, otherwise do nothing.
	\end{itemize}
	\item Else, $W(t-1) < -\tau$,
	\begin{itemize}
		\item if there is a feasible matching between an item of class in $N$ and another of class in $N \cup R$, realise it with probability $\delta + \delta_1$, and do nothing with the newly arriving item;
		\item else
		\begin{itemize}
			\item if there is a class-$v$ item such that $u \in N$ and $v \in N \cup R$ or vice versa, realise it with probability $\frac{\delta + \delta_1}{\mu(N(N_u) \cap (N \cup R)) - \mu(N_u)}$;
			\item else match it whenever possible.
		\end{itemize}
	\end{itemize}
\end{itemize}

It suffices to find the bottleneck $U^*$ and choose a suitable value for $\delta_1$, which can be made upon a choice of $\varepsilon_0$, which in turns depends on the $\delta$. It boils down to finding $U^*$, which a priori is not trivial algorithmically.

The problem can be formulate as follows: find a \emph{non-empty} independent set $U^*$ such that
\[
	\mu(N(U^*)) - \mu(U^*) = \min_{U-\text{independent}} \mu(N(U)) - \mu(U).
\]

A way to rephrase it as an integer programming problem is to assign to $U^*$ a tuple $x = (x_u)_{u \in V}$ where
\[
	x_u =
	\begin{cases}
		-1 & \text{ if } u \in U \\
		1 & \text{ if } u \in N(U)\\
		0 & \text{ otherwise}.
	\end{cases}
\]
The fact that $U^*$ is an independent set implies that for all $\{u, v\} \in E$, we have $x_u + x_v \geq 0$; conversely, given a tuple $x = (x_u)_{u \in V} \in \{-1, 0, 1\}^V$ satisfying $x_u + x_v \geq 0$ for all $\{u, v\} \in E$, we have that the set $U^* = \{u \mid x_u = -1\}$ is an independent set, and for all $u \in V$ such that $x_u = -1$, all edges $\{u, v\}$ must have $x_v = 1$, so the set $\{v \mid x_v = -1\}$ \emph{contains} (though not necessarily equals) $N(U^*)$.

Finally, by abuse of notation, let $\mu = (\mu_u)_{u \in V}$ be the tuple given by $\mu_u = \mu(\{u\})$, the problem above can now be rephrased as
\begin{equation}
	\label{eq: integer programming}
	\begin{aligned}
		& \text{minimize} & \sum_{u \in V} \mu_u x_u & \\
		& \text{subject to} \quad& x_u + x_v& \geq 0, \quad & \{u, v\} \in E\\
		& & x_u & \in \{-1, 0, 1\} \quad & u \in V
	\end{aligned}.
\end{equation}

There remains only one technical issue, that the integer programming problem has not taken into account the constraint of non-emptiness of $U^*$. In fact, under the \texttt{NCOND}, the solution to this problem is precisely $0$, given when $x_u = 0$ for all $u \in V$, or when, equivalently, $U^*$ is an empty set. A way to mitigate this is to manually require $U^*$ to contain a given vertex $u^*$, which means setting $x_{u^*} = -1$, and solving this problem $|V|$ times, once for each $u^* \in V$.

Naturally, we have a linear programming relaxation of \eqref{eq: integer programming} with the constraint $x_{u^*} = -1$, simply by enlarging the domain of $x$.
\begin{equation}
	\label{eq: linear programming}
	\begin{aligned}
		& \text{minimize} & \sum_{u \in V} \mu_u x_u & \\
		& \text{subject to} \quad& x_u + x_v& \geq 0, \quad & \{u, v\} \in E\\
		& & x_u & \in [-1,1] \quad & u \in V \\
		& & x_{u^*} = 1
	\end{aligned}
\end{equation}

Remarkably, it suffices to solve \eqref{eq: linear programming}.

\begin{lemma}
	\label{lemma: total unimodularity}
	\eqref{eq: linear programming} admits constructive integer optimal solutions.
\end{lemma}
\begin{proof}
	Let $x^*$ be an optimal solution of $\eqref{eq: linear programming}$ and $x$ be the rounding of $x^*$, defined by
	\[
		x_u = \begin{cases}
			-1 & \text{ if } x_u < 0 \\
			0 & \text{ if } x_u = 0 \\
			1 & \text{ if } x_u > 0
		\end{cases}.
	\]
	This is a feasible solution, as the only way for $x_u + x_v < 0$ is that $(x_u, x_v) \in \{(-1, 0), (0, -1), (-1, -1)\}$, implying that $x_u^* + x_v^* < 0$. We claim that $x^*$ is also optimal, meaning that $\sum_{u \in V} \mu_u x_u \leq \sum_{u \in V} \mu_u x_u^*$. 
	
	Indeed, suppose the contrary, that $\sum_{u \in V} \mu_u x_u > \sum_{u \in V} \mu_u x_u^*$. Let $y = (y_u)_{u \in V}$ be given by $y_u = x_u^* - x_u$, we have $\sum_{u \in V} \mu_u y_u < 0$. Consider $x'_u = x_u^* - \varepsilon y_u$ for some $\varepsilon > 0$ to be fixed later, we have that for all edges $\{u, v\} \in E$, 
	\[
		x'_u + x'_v = x_u^* + x_v^* + \varepsilon\left(y_u + y_v\right).
	\]
	If $x_u^* + x_v^* = 0$, then $x_u + x_v = 0$ and $y_u + y_v = 0$, thus $x'_u + x'_v = 0$. Otherwise, we have $|y_u + y_v| \leq 4$, so it suffices to choose $0 < \varepsilon < \frac{1}{4} \min_{x_u^* + x_v^* > 0} x_u^* + x_v^*$.
	
	Finally, this rounding procedure does not affect the constraint $x_{u^*} = -1$, thus we have that $x'$ is a feasible solution. Moreover, 
	\[
		\sum_{u \in V} \mu_u x'_u = \sum_{u \in V} \mu_u x_u^* + \varepsilon \sum_{u \in V} \mu_u y_u < \sum_{u \in V} \mu_u x_u^*,
	\]
	contradicting the fact that $x^*$ is an optimal solution.
\end{proof}

As a consequence, finding $U^*$ can be done by rounding an optimal solution of \eqref{eq: linear programming}. Solving \eqref{eq: linear programming} can be done in polynomial time, for example in $O(V^2 E^{3/2})$ using the interior-point method. Finding the bottleneck can then be done in $O(V^3 E^{3/2})$.
	\section{Conclusion}
\label{section: conclusion}

Using workload relaxation technique, we have shown how to construct a policy implementable in polynomial time and approximately optimal with respect to average cost criterion, with bounded regret.

Whilst much of the lower bound construction is analogous to that of the bipartite case, the proof of upper bound and the policy construction is particular to this matching model. 

On the one hand, in the bipartite case, this was done via interpreting the matching probabilities as a solution of a flow problem and perturbing it appropriately. Here, we use instead purely combinatorial arguments.

Moreover, whilst finding the bottleneck is essential for policy construction, unlike the bipartite case where it is shown to be solvable in polynomial time \cite{Busic2013} by solving the flow problem as mentioned above, this question was not addressed for the general case.

Here, we show that it is also solvable in polynomial time via a different technique, namely interpreting the bottleneck as a solution of an integer programming problem, then showing that the linear programming relaxation is totally dual integral. As such, it suffices to solve the latter using suitable algorithms for linear programming, such as the interior-point method.

On the other hand, many parts of the arguments in this article is particular to the matching model on \emph{graphs}, and \emph{not hypergraphs}. Whilst one may expect that a similar result holds for the hypergraph case and beyond, finding the correct generalisations of the arguments here is not a trivial task, and is left as a topic of future works.
	
	\bibliographystyle{ieeetr}
	\bibliography{refs}

\begin{thebibliography}{10}

\bibitem{Busic2015}
A.~Bǔs{\'{i}}c and S.~Meyn, ``{Approximate optimality with bounded regret in
  dynamic matching models},'' {\em Performance Evaluation Review}, vol.~43,
  no.~2, pp.~75--77, 2015.

\bibitem{VonBriel2021}
D.~von Briel and S.~Dolnicar, ``{The evolution of Airbnb's competitive
  landscape},'' {\em Airbnb before, during and after COVID-19}, pp.~79--100,
  2021.

\bibitem{Mairesse2016}
J.~Mairesse and P.~Moyal, ``{Stability of the stochastic matching model},''
  {\em Journal of Applied Probability}, vol.~53, no.~4, pp.~1064--1077, 2016.

\bibitem{Comte2021}
C.~Comte, F.~Mathieu, S.~M. Varma, and A.~Bu{\v{s}}i{\'{c}}, ``{Online
  Stochastic Matching: A Polytope Perspective},'' 2021.

\bibitem{StidhamJr.1978}
S.~{Stidham Jr.}, ``{Socially and Individually Optimal Control of Arrivals To a
  Gi/M/1 Queue.},'' {\em Management Science}, vol.~24, no.~15, pp.~1598--1610,
  1978.

\bibitem{Ross1989}
K.~W. Ross and R.~Varadarajan, ``{Markov decision processes with sample path
  constraints: the communicating case},'' {\em Operations Research}, vol.~37,
  no.~5, pp.~780--790, 1989.

\bibitem{Helantera2014}
I.~Helanter{\"{a}}, K.~Salmela, L.~Kyll{\"{o}}nen, P.~Koskinen,
  C.~Gr{\"{o}}nhagen-Riska, and P.~Finne, ``{Pretransplant dialysis duration
  and risk of death after kidney transplantation in the current era},'' {\em
  Transplantation}, vol.~98, no.~4, pp.~458--464, 2014.

\bibitem{Liu2022}
X.~Liu and A.~Weerasinghe, ``{Admission Control for Double-ended Queues},''
  {\em SIAM Journal on Applied Mathematics}, vol.~81, pp.~1116--1140, jan 2022.

\bibitem{Nazari2019}
M.~Nazari and A.~L. Stolyar, ``{Reward maximization in general dynamic matching
  systems},'' {\em Queueing Systems}, vol.~91, no.~1-2, pp.~143--170, 2019.

\bibitem{Gupta2024}
V.~Gupta, ``{Algorithm for Multiway Matching with Bounded Regret},'' {\em
  Operations Research}, vol.~72, no.~3, p.~1139, 2024.

\bibitem{Kerimov2024}
S.~Kerimov, I.~Ashlagi, and I.~Gurvich, ``{Dynamic Matching: Characterizing and
  Achieving Constant Regret},'' {\em Management Science}, vol.~70,
  pp.~2799--2822, may 2024.

\bibitem{Kerimov2025}
S.~Kerimov, I.~Ashlagi, and I.~Gurvich, ``{On the Optimality of Greedy Policies
  in Dynamic Matching},'' {\em Operations Research}, vol.~73, pp.~560--582, jan
  2025.

\bibitem{Kerimov2026}
S.~Kerimov, P.~Qian, M.~Yang, and S.~H. Yu, ``{Availability is all you need:
  achieving optimal regret with minimal information for dynamic matching},''
  feb 2026.

\bibitem{Wei2023}
Y.~Wei, J.~Xu, and S.~H. Yu, ``{Constant Regret Primal-Dual Policy for
  Multi-way Dynamic Matching},'' {\em SIGMETRICS 2023 - Abstract Proceedings of
  the 2023 ACM SIGMETRICS International Conference on Measurement and Modeling
  of Computer Systems}, pp.~79--80, 2023.

\bibitem{Busic2013}
A.~Bu{\v{s}}i{\'{c}}, V.~Gupta, and J.~Mairesse, ``{Stability of the bipartite
  matching model},'' {\em Advances in Applied Probability}, vol.~45, no.~2,
  pp.~351--378, 2013.

\bibitem{MahavirVarma2020}
S.~{Mahavir Varma}, P.~Bumpensanti, S.~{Theja Maguluri}, and H.~Wang,
  ``{Dynamic Pricing and Matching for Two-Sided Queues},'' {\em Performance
  Evaluation Review}, vol.~48, no.~1, pp.~105--106, 2020.

\bibitem{Yang2025}
Z.~Yang, S.~M. Varma, and L.~Ying, ``{Near-Optimal Regret-Queue Length Tradeoff
  in Online Learning for Two-Sided Markets},'' {\em Advances in Neural
  Information Processing Systems}, vol.~38, pp.~161770--161806, 2025.

\bibitem{Yang2026}
Z.~Yang and L.~Ying, ``{Learning-Based Pricing and Matching for Two-Sided
  Queues},'' {\em Stochastic Systems}, vol.~16, no.~1, pp.~22--43, 2026.

\bibitem{Hu2022}
M.~Hu and Y.~Zhou, ``{Dynamic Type Matching},'' {\em Manufacturing and Service
  Operations Management}, vol.~24, no.~1, pp.~125--142, 2022.

\bibitem{Ozkan2020}
E.~{\"{O}}zkan and A.~R. Ward, ``{Dynamic matching for real-time ride
  sharing},'' {\em Stochastic Systems}, vol.~10, no.~1, pp.~29--70, 2020.

\bibitem{Banerjee2018}
S.~Banerjee, Y.~Kanoria, and P.~Qian, ``{Large Deviations Optimal Scheduling of
  Closed Queueing Networks},'' 2018.

\bibitem{Amanihamedani2025}
A.~Amanihamedani, A.~Aouad, and A.~Saberi, ``{Adaptive Approximation Schemes
  for Matching Queues},'' {\em Proceedings of the Annual ACM Symposium on
  Theory of Computing}, pp.~1454--1464, 2025.

\bibitem{Zenios1999}
S.~A. Zenios, ``{Modeling the transplant waiting list: A queueing model with
  reneging},'' {\em Queueing Systems}, vol.~31, no.~3-4, pp.~239--251, 1999.

\bibitem{Cadas2022}
A.~Cadas, J.~Doncel, and A.~Bu{\v{s}}i{\'{c}}, ``{Analysis of an optimal policy
  in dynamic bipartite matching models},'' {\em Performance Evaluation},
  vol.~154, 2022.

\bibitem{Rahme2021}
Y.~Rahme and P.~Moyal, ``{A stochastic matching model on hypergraphs},'' {\em
  Advances in Applied Probability}, vol.~53, no.~4, pp.~951--980, 2021.

\bibitem{Gurvich2014}
I.~Gurvich and A.~Ward, ``{On the Dynamic Control of Matching Queues},'' {\em
  Stochastic Systems}, vol.~4, no.~2, pp.~479--523, 2014.

\bibitem{Nguyen2026}
D.~D. Nguyen and A.~Bu{\v{s}}i{\'{c}}, ``{Stability in stochastic hypergraph
  matching I: necessary and sufficient criteria},'' 2026.

\bibitem{Meyn2003}
S.~P. Meyn, ``{Sequencing and routing in multiclass queueing networks part II:
  Workload relaxations},'' {\em SIAM Journal on Control and Optimization},
  vol.~42, no.~1, pp.~178--217, 2003.

\bibitem{Meyn2005}
S.~Meyn, ``{Dynamic safety-stocks for asymptotic optimality in stochastic
  networks},'' {\em Queueing Systems}, vol.~50, no.~2-3, pp.~255--297, 2005.

\bibitem{Meyn2009}
S.~Meyn, ``{Stability and Asymptotic Optimality of Generalized MaxWeight
  Policies},'' {\em SIAM Journal on Control and Optimization}, vol.~47, no.~6,
  pp.~3259--3294, 2009.

\bibitem{Meyn2007}
S.~Meyn, {\em {Control Techniques for Complex Networks}}, vol.~36.
\newblock Cambridge University Press, dec 2007.

\end{thebibliography}
\end{document}